\documentclass[journal]{IEEEtran}

\usepackage{algorithm}
\usepackage{algpseudocode}
\usepackage{amsmath}
\usepackage{amssymb}
\usepackage{amsthm}
\usepackage{graphicx}
\usepackage{tikz}
\usetikzlibrary{arrows.meta}
\usepackage[hyphens]{url}
\usepackage[hidelinks]{hyperref}
\theoremstyle{plain}
\newtheorem{theorem}{Theorem}
\newtheorem{proposition}[theorem]{Proposition}

\theoremstyle{remark}

\newcounter{algpart}[algorithm]
\renewcommand{\thealgpart}{\thealgorithm.\arabic{algpart}}

\begin{document}

\title{An Efficient Integrated Residual Integrator for\\ Direct Multiple Shooting in Optimal Control}

\author{Kailai Shi$^{1}$, Eric C. Kerrigan$^{1,2}$, Simos A. Evangelou$^{1}$
\thanks{$^{1}$Kailai Shi, Eric C. Kerrigan and Simos A. Evangelou are with
        the Department of Electrical \& Electronic Engineering,
        Imperial College London, SW7 2AZ, U.K.,\protect\\
        {\tt\small lester.shi22@imperial.ac.uk},\protect\\
        {\tt\small e.kerrigan@imperial.ac.uk},\protect\\
        {\tt\small s.evangelou@imperial.ac.uk}}
\thanks{$^{2}$Eric C. Kerrigan is also with the Department of Aeronautics,
        Imperial College London, SW7 2AZ, U.K.}
}

\AddToHookNext{shipout/background}{%
  \put(0.5\paperwidth,-\dimexpr\paperheight-0.35in\relax){\makebox[0pt][c]{\normalfont\footnotesize
    This work has been submitted to the IEEE for possible publication. Copyright may be transferred without notice, after which this version may no longer be accessible.}}}
\maketitle

\begin{abstract}
We propose an integrator for direct multiple shooting in optimal control that minimises the squared norm of the residual of the dynamics integrated over each shooting interval.
The residual is thereby suppressed over the whole interval rather than at collocation points only.
Existing integrated residual methods are all collocation-type, so the residual minimisation enters the nonlinear program as a constraint with vanishing gradients or a penalty that needs repeated solves, with neither formulation being easy to warm start.
We instead build the residual minimisation into the integrator of direct multiple shooting, leaving the structure of the nonlinear program unchanged.
The integrator is implemented in \texttt{acados} and benchmarked against its implicit Runge--Kutta integrator, showing improved efficiency for a range of problems.
Compared with Gauss--Legendre, it reaches a post-assessed residual up to 17.6 times smaller on the same mesh and has a better stiff limit.
\end{abstract}

\begin{IEEEkeywords}
nonlinear model predictive control, optimal control, dynamic optimisation
\end{IEEEkeywords}

\section{Introduction}
\label{sec:intro}

Model predictive control (MPC) solves an optimal control problem (OCP) over a finite prediction horizon at every sampling instant, and applies only the first part of the optimal input.
Closed-loop performance therefore rests on solving a sequence of OCPs reliably and within the sampling period.
A direct method discretises an OCP into a nonlinear program (NLP), a process called transcription, and is easier to implement than an indirect method on large problems~\cite{Rao2009}.
In nonlinear MPC (NMPC) the NLP is generally solved by sequential quadratic programming (SQP), as each solve can be warm started from the previous one.

Direct methods differ in two respects.
The first is how the state trajectory is represented and optimised.
In direct collocation, both the states and the control are decision variables in the optimisation problem, whereas in direct shooting the control is optimised and the states are obtained by integrating the dynamics.
In direct multiple shooting, within each shooting interval, an integrator propagates the state from the beginning to the end of the interval using the control input.
Consequently, only the states at the interval boundaries are included as decision variables in the NLP~\cite{Rao2009}.

The second difference is how the dynamics are enforced within each interval.
An implicit Runge--Kutta (IRK) scheme, whether used within a direct collocation transcription or as an integrator, forces the residual of the dynamics to vanish at its collocation points only.
The residual may therefore remain large between these points, so solving the NLP to a tight tolerance does not guarantee an accurate trajectory~\cite{Nie2023}.
An integrated residual method (IRM) instead minimises or constrains the integral of the squared 2-norm of the residual over the whole trajectory, an approach dating back to the 1960s~\cite{Balakrishnan1968}.
The squared norm is the smooth form for which convergence has been proved~\cite{Neuenhofen2021}.
The residual is thereby suppressed over the entire trajectory and across the equations, and a higher accuracy is reached on the same mesh~\cite{Nie2023}.
This higher overall accuracy does not necessarily correspond to a smaller nodal error, however, as the residual is distributed across the trajectory rather than zeroed specifically at the nodes.
This paper proposes an integrator built on an IRM.

Existing IRMs can be broadly classified into the direct alternating integrated residual (DAIR) method~\cite{Nie2023} and quadrature penalty methods (QPM)~\cite{Neuenhofen2021}.
DAIR enforces the integrated residuals as nonlinear inequality constraints with small tolerances that specify the required accuracy of the dynamics~\cite{Nie2023}.
Near zero residual, the first-order change of a squared-residual constraint can be small even when its curvature remains significant.
Its linearisation may therefore poorly represent the constraint.
Such an NLP is difficult for solvers, especially for an SQP, whose quadratic subproblems (QPs) rely heavily on constraint linearisation.
DAIR has instead been implemented using the interior point solver IPOPT~\cite{Nie2023, Waechter2006}, although IPOPT is hard to warm start.

QPM instead embed the integrated residual in the objective as a penalty term~\cite{Neuenhofen2021}.
The resulting NLP can be solved by an SQP method, but an accurate solution requires multiple solves on refined meshes with carefully controlled penalty parameter updates to avoid bias.
Each update changes the NLP, so the sequence is hard to warm start and generally slower than a single solve; QPM therefore do not suit NMPC natively.

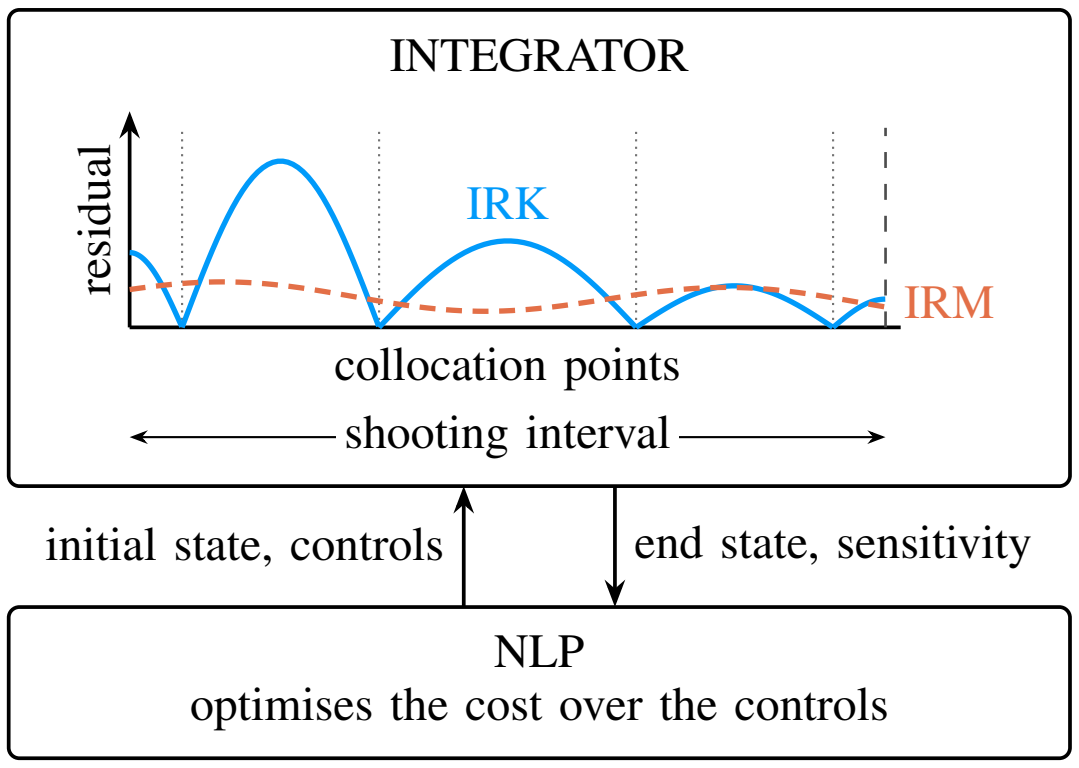
\begin{figure}
    \centering
    \definecolor{jblue}{HTML}{009AFA}
\definecolor{jorange}{HTML}{E36F47}
\begin{tikzpicture}[
    x=5.0cm, y=1.1cm,
    >={Stealth[length=1.8mm]},
    font=\fontsize{9pt}{10pt}\selectfont,
    arc/.style={line width=1.0pt},
    axisline/.style={line width=0.7pt},
    nodeline/.style={densely dotted, black!55, line width=0.4pt},
    box/.style={rounded corners=2pt, line width=0.7pt},
  ]
  \def\ytop{1.30}
  \def\boxl{-0.80cm}  \def\boxr{6.22cm}  \def\boxm{2.71cm}
  \def\intb{-1.05cm}  \def\intt{2.10cm}
  \def\nlpb{-2.85cm}  \def\nlpt{-1.85cm}
  \def\xin{2.21cm}    \def\xout{3.21cm}

  \draw[box] (\boxl,\intb) rectangle (\boxr,\intt);
  \node at (\boxm,1.80cm) {INTEGRATOR};

  \draw[->,axisline] (0,0) -- (0,\ytop);
  \draw[axisline] (0,0) -- (1.02,0);
  \node[rotate=90,anchor=south] at (0,{\ytop/2}) {residual};

  \foreach \c in {0.0694,0.3300,0.6700,0.9306}
    \draw[nodeline] (\c,0) -- (\c,{\ytop-0.10});
  \draw[dashed,black!70,line width=0.5pt] (1,0) -- (1,{\ytop-0.10});

  \foreach \a/\b/\A in {0.0694/0.3300/1.00, 0.3300/0.6700/0.52, 0.6700/0.9306/0.25}
    \draw[arc,jblue,samples=40,domain=\a:\b,variable=\x]
      plot (\x,{\A*sin(180*(\x-\a)/(\b-\a))});
  \draw[arc,jblue,samples=30,domain=0:0.0694,variable=\x] plot (\x,{0.45*cos(90*\x/0.0694)});
  \draw[arc,jblue,samples=30,domain=0.9306:1,variable=\x] plot (\x,{0.17*sin(90*(\x-0.9306)/0.0694)});

  \draw[arc,jorange,densely dashed,samples=90,domain=0:1,variable=\x]
    plot (\x,{0.20+0.08*sin(540*\x+20)-0.05*\x});

  \node[jblue,above] at (0.50,0.54) {IRK};
  \node[jorange,right,align=left] at (1.0,0.15) {IRM};

  \node[below] at (0.50,-0.01) {collocation points};
  \draw[{Stealth[length=1.2mm]}-{Stealth[length=1.2mm]},line width=0.4pt] (0,-0.66) -- (1,-0.66)
    node[midway,fill=white,inner sep=1.5pt] {shooting interval};

  \draw[box] (\boxl,\nlpb) rectangle (\boxr,\nlpt);
  \node[align=center] at (\boxm,-2.35cm) {NLP\\ optimises the cost over the controls};

  \draw[->,axisline] (\xin,\nlpt) -- (\xin,\intb)
    node[midway,left] {initial state, controls};
  \draw[->,axisline] (\xout,\intb) -- (\xout,\nlpt)
    node[midway,right] {end state, sensitivity};
\end{tikzpicture}
    \caption{IRK and IRM as the integrator of direct multiple shooting.}
    \label{fig:concept}
\end{figure}

DAIR and QPM are collocation-type transcriptions, optimising every state parameter alongside the controls in one NLP.
The idea behind an IRM is itself an optimisation problem: given the controls, find the states that minimise the integrated residual.
Optimising the cost over the controls on top of an IRM is bilevel, and direct multiple shooting has exactly that structure.
At the lower level the integrator eliminates the state parameters for the given controls and initial state and returns the end state with its sensitivity.
At the upper level the NLP optimises the cost over the controls and the states at the interval boundaries while satisfying the dynamics.
Minimising the integrated residual is exactly such a lower-level problem.
An IRM therefore fits naturally as the integrator of a multiple shooting scheme, and the NLP stays the standard multiple shooting NLP, free of the difficulties mentioned previously.
Fig.~\ref{fig:concept} illustrates such a multiple shooting scheme, with the residual of IRK and IRM sketched on one shooting interval.

The integrator is implemented in \texttt{acados}~\cite{Verschueren2022}, as the package is modular and widely used, and a comparison between its integrators leaves all other parts the same.

The contributions are as follows:
\begin{itemize}
    \item An IRM integrator for direct multiple shooting, the first IRM aimed at efficient NMPC.
    \item A sensitivity of the integrator that keeps the solve time close to that of IRK, with an analysis of its accuracy.
    \item An implementation in \texttt{acados}, benchmarked against its IRK integrator; IRM is more efficient for a range of problems and better than Gauss--Legendre in the stiff limit.
\end{itemize}

\section{An Integrated Residual Integrator}
\label{sec:method}

\subsection{Transcription and Parametrisation}
\label{sec:transcription}

For ease of illustration and without loss of generality, consider a fixed end-time OCP where $t_0$ and $t_f$ are known, without path and terminal constraints, as the integrator depends only on the dynamics:
\begin{subequations}
    \label{eq:ocp}
    \begin{align}
        & \min_{x(\cdot),u(\cdot)}\; \int_{t_0}^{t_f} L\big(x(t),u(t)\big)\,\mathrm{d}t
        \label{eq:ocp-l} \\
        & \text{s.t.}\quad
        F \big(\dot{x}(t),x(t),u(t)\big) = 0 ,
        && \forall t \in \mathcal{T}\ \text{a.e.} ,
        \label{eq:ocp-f} \\
        & \phantom{\text{s.t.}\quad}
        x(t_0) = x_0 ,
        \label{eq:ocp-b}
    \end{align}
\end{subequations}
where $\mathcal{T} := [t_0,t_f]$, a.e.\ stands for almost everywhere in the Lebesgue sense,
$x : \mathcal{T} \to \mathbb{R}^{n_x}$ denotes the absolutely continuous state variables,
$\dot{x} : \mathcal{T} \to \mathbb{R}^{n_x}$ denotes their time derivatives, which are well defined almost everywhere,
$u : \mathcal{T} \to \mathbb{R}^{n_u}$ denotes the control inputs, which can be discontinuous,
$L : \mathbb{R}^{n_x} \times \mathbb{R}^{n_u} \to \mathbb{R}$ denotes the Lagrange cost,
$F : \mathbb{R}^{n_x} \times \mathbb{R}^{n_x} \times \mathbb{R}^{n_u} \to \mathbb{R}^{n_F}$ denotes the system dynamics,
and $x_0 \in \mathbb{R}^{n_x}$ is a given initial state.

The decision variables of \eqref{eq:ocp} are the functions $x(\cdot)$ and $u(\cdot)$, so the problem is infinite-dimensional.
Direct methods approximate those functions by finitely many parameters, turning the problem into a finite-dimensional optimisation problem.
Since~\eqref{eq:ocp-f} contains $\dot x$, the state parameters must be determined by an integration scheme.
IRK schemes are the usual choice, and the pseudospectral schemes among them are the state of the art, converging at an exponential rate in the number of collocation points for smooth solutions~\cite{Rao2009}.

Pseudospectral IRK and IRMs, the focus of this paper, are built on a partition ${t_0 < t_1 < \cdots < t_K = t_f}$ of the time domain into intervals $\mathcal{T}^{(k)} := [t_{k-1}, t_k]$ for ${k \in \mathbb{I}_K \setminus \{0\}}$, where $\mathbb{I}_N := \{0,1,\ldots,N\}$.
On each interval the state is approximated by a Lagrange interpolating polynomial at nodes $\mathbb{T}_S^{(k)} := \big\{\tau_0^{(k)}, \tau_1^{(k)}, \ldots, \tau_{N_s}^{(k)}\big\} \subset \mathcal{T}^{(k)}$, where $\tau_0^{(k)} = t_{k-1}$, as
\begin{equation}
    \label{eq:poly}
    x(t) \approx \tilde x^{(k)}\big(t; s^{(k)}\big) := \sum_{j=0}^{N_s} s_j^{(k)} \cdot \mathcal{L}_j^{(k)}(t) ,
    \quad t \in \mathcal{T}^{(k)} ,
\end{equation}
where $\mathcal{L}_j^{(k)}$ is the Lagrange basis polynomial associated with $\tau_j^{(k)}$, and $s^{(k)} := \big(s_0^{(k)},\ldots,s_{N_s}^{(k)}\big)$ collects the nodal state parameters, with $s_j^{(k)} \in \mathbb{R}^{n_x}$.
By the interpolating property, $\tilde{x}^{(k)}(\tau_j^{(k)};s^{(k)}) = s_j^{(k)}$, so each parameter is the approximate state at its node.
The control is likewise parametrised by a Lagrange interpolant $\tilde{u}^{(k)}(t;v^{(k)})$, defined on a separate node set, with $v^{(k)} \in \mathbb{R}^{n_v}$ collecting its parameters.

\subsection{Enforcing the Dynamics}
\label{sec:enforce}

The parametrisation \eqref{eq:poly} is exact only if the solution of \eqref{eq:ocp-f} is a polynomial of degree at most $N_s$.
Even for the linear dynamics $\dot x(t) = x(t)$, the solution $x(t) = x(t_0)e^{t-t_0}$ cannot be represented exactly by a finite-degree polynomial, so approximation errors are to be expected.
Substituting the approximated trajectories into the dynamics leaves a residual
\begin{equation}
    \label{eq:res}
    \epsilon^{(k)}(t) := F\big(\dot{\tilde x}^{(k)}(t;s^{(k)}),\, \tilde x^{(k)}(t;s^{(k)}),\, \tilde u^{(k)}(t;v^{(k)})\big) ,
\end{equation}
which is defined for every $t \in \mathcal{T}^{(k)}$.

The approximation error is then assessed by the residual integrated over the interval~\cite{Betts2020}, here in the squared 2-norm as the accuracy measure of the dynamic satisfaction~\cite{Nie2023, Kerrigan2020},
\begin{equation}
    \label{eq:local}
    R^{(k)} := \int_{\mathcal{T}^{(k)}} \frac{1}{2} \big\lVert \epsilon^{(k)}(t) \big\rVert_2^2 \, \mathrm{d}t .
\end{equation}

Direct collocation enforces \eqref{eq:ocp-f} by requiring the residual to vanish at a finite set of collocation points $\mathbb{T}_F^{(k)} \subset \mathcal{T}^{(k)}$,
\begin{equation}
    \label{eq:coll}
    \epsilon^{(k)}(t) = 0 , \qquad \forall t \in \mathbb{T}_F^{(k)} .
\end{equation}
An IRM instead minimises the residual over the entire interval, with the integral in \eqref{eq:local} evaluated by quadrature,
\begin{equation}
    \label{eq:irm}
    \min_{s^{(k)}} \; \mathcal{R}^{(k)} ,
    \quad
    \mathcal{R}^{(k)} := \sum_{q=1}^{N_q} \frac{w_q}{2} \big\lVert \epsilon^{(k)}(t_q^{(k)}) \big\rVert_2^2 \approx R^{(k)} ,
\end{equation}
where $t_q^{(k)} \in \mathbb{T}_Q^{(k)} \subset \mathcal{T}^{(k)}$ denote the quadrature nodes and $w_q$ the corresponding weights, with $N_q > N_s$, as $N_q = N_s$ would recover \eqref{eq:coll} at the quadrature nodes~\cite{Nie2023}.
For a differential-algebraic equation (DAE) system $F\big(\dot x, x, z, u\big) = 0$, the algebraic variables $z$ are parametrised in the same manner as the control, and their parameters are appended to $s^{(k)}$ as unknowns of \eqref{eq:irm}.
The derivation and analysis below are given for systems of ordinary differential equations of the form \eqref{eq:ocp-f}, but can be easily extended to DAEs in a similar way.

\subsection{Direct Multiple Shooting}
\label{sec:shooting}

For a prescribed initial state $s_0^{(k)}$ and control parameters $v^{(k)}$, the remaining state parameters on interval $\mathcal{T}^{(k)}$ are obtained from either \eqref{eq:coll} or \eqref{eq:irm}.
The two direct methods differ in whether these parameters are retained in the NLP.
Direct collocation treats all components of $s^{(k)}$ as decision variables and imposes \eqref{eq:coll} as constraints.
Direct multiple shooting instead retains only the interval-boundary states $\tilde x_0,\ldots,\tilde x_K$ and the control parameters as NLP variables.
The remaining state parameters are eliminated by the shooting map $\phi^{(k)}:\mathbb{R}^{n_x}\times\mathbb{R}^{n_v}\to\mathbb{R}^{n_x}$, which maps the initial state and control parameters to the predicted end state:
\begin{equation}
    \label{eq:shoot}
    \tilde x_k = \phi^{(k)}\bigl(\xi^{(k)}\bigr),
    \qquad
    \xi^{(k)} := \bigl(\tilde x_{k-1},v^{(k)}\bigr).
\end{equation}
In the multiple-shooting formulation, $s_0^{(k)}$ is supplied through $\xi^{(k)}$, so hereafter $s^{(k)}\in\mathbb{R}^{N_s n_x}$ denotes only the internal state parameters $\bigl(s_1^{(k)},\ldots,s_{N_s}^{(k)}\bigr)$, over which \eqref{eq:irm} is minimised.
The original OCP then becomes the following NLP
\begin{subequations}
    \label{eq:nlp}
    \begin{align}
        & \min_{\tilde x,\,v}\; \sum_k \ell^{(k)}\bigl(\xi^{(k)}\bigr)
        \label{eq:nlp-l} \\
        & \text{s.t.}\quad
        \tilde x_k = \phi^{(k)}\bigl(\xi^{(k)}\bigr),
        && k \in \mathbb{I}_K\setminus\{0\},
        \label{eq:nlp-f} \\
        & \phantom{\text{s.t.}\quad}
        \tilde x_0 = x_0,
        \label{eq:nlp-b}
    \end{align}
\end{subequations}
where $\tilde x:=\bigl(\tilde x_0,\ldots,\tilde x_K\bigr)$, $v:=\bigl(v^{(1)},\ldots,v^{(K)}\bigr)$, and $\ell^{(k)}$ approximates the integral in \eqref{eq:ocp-l} over the interval $\mathcal{T}^{(k)}$.

In MPC, \eqref{eq:nlp} is solved at every sampling instant, and SQP is the usual choice of solver, as real-time and embedded implementations favour structure-exploiting methods over general-purpose NLP solvers~\cite{Verschueren2022}.
On this route, each QP requires the linearised constraints of \eqref{eq:nlp}.
The only nonlinear constraint is \eqref{eq:nlp-f}, with its linearisation in the QP step directions $\Delta\tilde x_k$ and $\Delta\xi^{(k)}$ given as
\begin{equation}
    \label{eq:lin}
    \tilde x_k + \Delta\tilde x_k = \phi^{(k)}\big(\xi^{(k)}\big) + \nabla \phi^{(k)} \cdot \Delta \xi^{(k)} + o\big(\lVert \Delta \xi^{(k)} \rVert_2\big) .
\end{equation}
Each interval thus requires both $\phi^{(k)}$ and its sensitivity $\nabla\phi^{(k)}$.
For a given $\xi^{(k)}$, an iterative stage solve determines $s^{\star(k)}(\xi^{(k)})$ from $g^{(k)}\bigl(s^{\star(k)}(\xi^{(k)});\xi^{(k)}\bigr)=0$.
For IRK, $g^{(k)}$ is $\epsilon^{(k)}$ as in \eqref{eq:coll}~\cite{Verschueren2022}.
For IRM, $g^{(k)}$ is from the stationarity \mbox{condition of \eqref{eq:irm}:}
\begin{equation}
    \label{eq:stat}
    g^{(k)}\bigl(s^{(k)};\xi^{(k)}\bigr)
    := \nabla_{s^{(k)}}\mathcal R^{(k)}\bigl(s^{(k)};\xi^{(k)}\bigr)=0.
\end{equation}
If $\partial g^{(k)}/\partial s^{(k)}$ is nonsingular at the selected stage solution, the implicit function theorem gives
\begin{equation}
    \label{eq:ift}
    \frac{\partial g^{(k)}}{\partial s^{(k)}}\cdot
    \frac{\mathrm d s^{\star(k)}}{\mathrm d\xi^{(k)}}
    =-\frac{\partial g^{(k)}}{\partial\xi^{(k)}}.
\end{equation}
The shooting map is $\phi^{(k)}\bigl(\xi^{(k)}\bigr)=\tilde x^{(k)}\bigl(t_k;\tilde x_{k-1},s^{\star(k)}(\xi^{(k)})\bigr)$ from \eqref{eq:poly}, with the chain rule yielding the sensitivity:
\begin{equation}
    \label{eq:chain}
    \nabla\phi^{(k)}
    = \frac{\partial \tilde x^{(k)}(t_k)}{\partial \xi^{(k)}}
    + \frac{\partial \tilde x^{(k)}(t_k)}{\partial s^{(k)}} \cdot
      \frac{\mathrm d s^{\star(k)}}{\mathrm d\xi^{(k)}} .
\end{equation}

\section{Algorithm of the Integrator}
\label{sec:design}

On each interval the integrator solves \eqref{eq:irm} by a Gauss--Newton method, which is efficient here because \eqref{eq:irm} is a nonlinear least-squares problem in which $\epsilon^{(k)}$ is expected to be small.
The method evaluates only the residual and its Jacobian $J^{(k)}(t) := \partial \epsilon^{(k)}(t) / \partial s^{(k)}$, abbreviated at the quadrature nodes as $\epsilon_q^{(k)}$ and $J_q^{(k)}$.
For the sensitivity, the gradient in \eqref{eq:stat} is
\begin{equation}
    \label{eq:grad}
    g^{(k)}=
    \nabla_{\!s^{(k)}} \mathcal{R}^{(k)}
    = \sum_q w_q \, {J_q^{(k)}}^\top \epsilon_q^{(k)} ,
\end{equation}
and \eqref{eq:ift} needs its derivative, the Hessian of $\mathcal{R}^{(k)}$,
\begin{equation}
    \label{eq:hess}
    \frac{\partial g^{(k)}}{\partial s^{(k)}}
    = \sum_q w_q \bigg(
        {J_q^{(k)}}^\top J_q^{(k)}
        + \sum_{i=1}^{n_F} \epsilon_{q,i}^{(k)} \, \nabla_{\!s^{(k)}}^2 \epsilon_{q,i}^{(k)}
      \bigg) ,
\end{equation}
where $\epsilon_{q,i}^{(k)}$ is the $i$th entry of $\epsilon_q^{(k)}$.
Getting the sensitivity therefore requires the Hessian of $F$, which the Gauss--Newton solve of \eqref{eq:irm} does not evaluate.
On top of that, in an SQP one may require the Lagrangian Hessian contribution from $\phi^{(k)}$, which further requires the third-order derivative of $F$.
With $J^{(k)}$ in \eqref{eq:grad}, an IRM requires derivatives of $F$ one order higher than IRK, and evaluating them makes the accuracy benefit of an IRM hard to justify.
Hence the dependence of $J^{(k)}$ on $s^{(k)}$ needs to be removed for an efficient implementation.

Freezing $J^{(k)}$ at the solution $s^{\star(k)}$ of \eqref{eq:stat} gives the constant matrices $J_q^{\star(k)} := J_q^{(k)}\big\rvert_{s^{\star(k)}}$, and replaces \eqref{eq:stat} by
\begin{equation}
    \label{eq:frozen}
    g^{\star(k)}\big(s^{(k)};\xi^{(k)}\big) := \sum_q w_q \, {J_q^{\star(k)}}^\top \epsilon_q^{(k)} = 0 .
\end{equation}
This removes the dependence of $J^{(k)}$ on $s^{(k)}$, and $s^{\star(k)}$ still solves \eqref{eq:frozen} at the current $\xi^{(k)}$.
Furthermore, \eqref{eq:ift} needs the derivatives of $g^{\star(k)}$ at $s^{\star(k)}$ only, where $J_q^{(k)} = J_q^{\star(k)}$:
\begin{align}
    \label{eq:gn}
    \frac{\partial g^{\star(k)}}{\partial s^{(k)}}
    &= \sum_q w_q \, {J_q^{\star(k)}}^\top J_q^{\star(k)}
     =: H^{\star(k)} , \\
    \label{eq:gxi}
    \frac{\partial g^{\star(k)}}{\partial \xi^{(k)}}
    &= \sum_q w_q \, {J_q^{\star(k)}}^\top
       \frac{\partial \epsilon_q^{(k)}}{\partial \xi^{(k)}}
     =: G_\xi^{\star(k)} ,
\end{align}
where $H^{\star(k)}$ is the Gauss--Newton matrix of the solve of \eqref{eq:irm} at $s^{\star(k)}$.
What \eqref{eq:ift} then returns is the frozen sensitivity
\begin{equation}
    \label{eq:sens}
    S^{\star(k)} := -(H^{\star(k)})^{-1} G_\xi^{\star(k)}
    \;\approx\; \frac{\mathrm{d}s^{\star(k)}}{\mathrm{d}\xi^{(k)}} ,
\end{equation}
and the $\nabla\phi^{\star(k)}$ it gives through \eqref{eq:chain} takes the place of $\nabla\phi^{(k)}$ in \eqref{eq:lin}.
In the method of weighted residuals~\cite{Kerrigan2020}, the residual is orthogonal to a finite set of test functions.
Collocation takes Dirac delta functions at the collocation points~\cite{Nie2023}, whereas an IRM takes the partial derivatives of the residual with respect to the state parameters.
Fixing them at $s^{\star(k)}$ gives \eqref{eq:frozen}, a Petrov--Galerkin scheme whose test space is optimal in the quadrature-weighted inner product of \eqref{eq:irm} for the dynamics linearised at $s^{\star(k)}$~\cite{Demkowicz2011}, and $S^{\star(k)}$ is the exact sensitivity of its solution.

Together, \eqref{eq:irm} and \eqref{eq:frozen} form the core of the integrator, implemented in \texttt{acados}~\cite{Verschueren2022} as Algorithm~\ref{alg:irm}, which supplies the QP constraint~\eqref{eq:lin}.
Algorithm~\ref{alg:gn} stops when the Gauss--Newton step has fallen to $\varepsilon$ or the iteration budget is spent, and its result is assumed to be the solution $s^{\star(k)}$ of \eqref{eq:stat}.

\begin{algorithm}
\caption{Core algorithm of the IRM integrator}
\label{alg:irm}
\begin{algorithmic}
\Require $\xi^{(k)}$, an initial guess $s^{(k)}$, a tolerance $\varepsilon$
\end{algorithmic}
\kern2pt\hrule\kern2pt
\refstepcounter{algpart}\label{alg:gn}
\noindent\textbf{Algorithm~\thealgpart} Gauss--Newton stage solve\par
\kern2pt\hrule\kern2pt
\begin{algorithmic}
\Repeat
    \State evaluate $\epsilon_q^{(k)}$ and $J_q^{(k)}$
    \State $H^{(k)} \gets \sum_q w_q \, {J_q^{(k)}}^\top J_q^{(k)}$
    \State solve $H^{(k)} \, \Delta s^{(k)} = - \sum_q w_q \, {J_q^{(k)}}^\top \epsilon_q^{(k)}$
    \State $s^{(k)} \gets s^{(k)} + \Delta s^{(k)}$
\Until{$\lVert \Delta s^{(k)} \rVert_\infty \le \varepsilon$ or maximum iterations reached}
\State $s^{\star(k)} \gets s^{(k)}$
\end{algorithmic}
\kern2pt\hrule\kern2pt
\refstepcounter{algpart}\label{alg:sens}
\noindent\textbf{Algorithm~\thealgpart} Sensitivity evaluation with frozen Jacobian\par
\kern2pt\hrule\kern2pt
\begin{algorithmic}
\State evaluate $J_q^{\star(k)}$, $H^{\star(k)}$ and $\partial \epsilon_q^{(k)} / \partial \xi^{(k)}$ at $s^{\star(k)}$
\State solve $H^{\star(k)} \, S^{\star(k)} = - \sum_q w_q \, {J_q^{\star(k)}}^\top \big(\partial \epsilon_q^{(k)} / \partial \xi^{(k)}\big)$
\State $\phi^{(k)} \gets \tilde x^{(k)}\big(t_k; \tilde x_{k-1}, s^{\star(k)}\big)$; $\nabla \phi^{\star(k)}$ from $S^{\star(k)}$ and \eqref{eq:chain}
\State \Return $\phi^{(k)}$, $\nabla \phi^{\star(k)}$
\end{algorithmic}
\end{algorithm}

\section{Analysis of the Integrator}
\label{sec:pg}

This section analyses the integrator by characterising the objective minimised by the Gauss--Newton stage solve, deriving the first-order error of $S^\star$, and assessing the cost of the stage solve.
For clarity, the analysis considers a single interval ($K=1$) and omits the superscript $(k)$.
It assumes that $F$ is twice continuously differentiable and that the matrix obtained by stacking the $J_q$ has full column rank at every iterate of Algorithm~\ref{alg:gn} and at $s^\star$.
It also specifies Gauss--Legendre quadrature in \eqref{eq:irm}, for which all weights satisfy $w_q>0$.

\subsection{The Gauss--Newton Stage Solve}
\label{sec:gn}

\begin{proposition}
    \label{prop:gn}
    With the stacked $J_q$ of full column rank, the step of Algorithm~\ref{alg:gn} is the unique minimiser of
    \begin{equation}
        \label{eq:gnstep}
        \min_{\Delta s} \; \sum_q \frac{w_q}{2}
          \big\lVert \epsilon_q + J_q \Delta s \big\rVert_2^2 .
    \end{equation}
\end{proposition}
By Proposition~\ref{prop:gn}, the Gauss--Newton stage solve minimises the integrated residual of the dynamics linearised at the current $s$.

\subsection{The Sensitivity and Its First-Order Error}
\label{sec:frozenerr}

At $s^\star$, the Hessian \eqref{eq:hess} reads $\partial g/\partial s = H^\star + E$, and the product rule on \eqref{eq:grad} gives $\partial g/\partial \xi = G_\xi^\star + E_\xi$, with
\begin{equation}
    \label{eq:EEx}
    E := \sum_q w_q \sum_i \epsilon_{q,i} \, \nabla_{\!s}^2 \epsilon_{q,i} ,
    \quad
    E_\xi := \sum_q w_q \sum_i \epsilon_{q,i} \, \frac{\partial^2 \epsilon_{q,i}}{\partial s \, \partial \xi} ,
\end{equation}
both at $s^\star$.
The frozen derivatives \eqref{eq:gn} and \eqref{eq:gxi} lack exactly these terms, so the first-order error $\mathrm{d}s^\star/\mathrm{d}\xi - S^\star$ comes from $E$ and $E_\xi$ alone, both linear in the residual values.
Write ${h := t_1 - t_0 = \sum_q w_q}$, and let matrix norms be the induced $2$-norms.
At $s^\star$, where \eqref{eq:irm} attains its minimum $\mathcal{R}$, define $M := \max_{q,i} \big\lVert \nabla_{\!s}^2 \epsilon_{q,i}\, S^\star + \partial^2 \epsilon_{q,i} / \partial s\, \partial \xi \big\rVert_2$.

\begin{theorem}
    \label{thm:gap}
    Let $H^\star + E$ be nonsingular.
    Then
    \begin{equation}
        \label{eq:gap}
        \frac{\mathrm{d}s^\star}{\mathrm{d}\xi} - S^\star
        = -(H^\star+E)^{-1}\big[\, E\, S^\star + E_\xi \,\big] ,
    \end{equation}
    and therefore
    \begin{equation}
        \label{eq:gapbound}
        \Big\lVert \frac{\mathrm{d}s^\star}{\mathrm{d}\xi} - S^\star \Big\rVert_2
        \le \big\lVert (H^\star+E)^{-1} \big\rVert_2 \, M \sqrt{2 n_F h \, \mathcal{R}} .
    \end{equation}
\end{theorem}
The bracket in \eqref{eq:gap} carries the Hessian of $F$, so the error of $S^\star$ is the nonlinearity of $F$ times the residual, mapped through $(H^\star+E)^{-1}$.
For linear dynamics, that Hessian vanishes, so $E = E_\xi = 0$ and $S^\star = \mathrm{d}s^\star/\mathrm{d}\xi$.
For nonlinear dynamics, one factor of the bound is $\sqrt{\mathcal{R}}$, which the stage solve minimises.

\subsection{The Frozen Jacobian and the Cost of the Stage Solve}
\label{sec:cost}

Each QP replaces the nonlinear $\phi$ by the linearisation \eqref{eq:lin}, whose zeroth-order term $\phi(\xi)$ is fixed by the $s^\star$ of Algorithm~\ref{alg:gn}, and the first-order term $\nabla \phi^\star$ by the frozen Jacobian of Algorithm~\ref{alg:sens}.
For a large step $\Delta \xi$, the linearisation is expected to be inaccurate even with the exact $\nabla \phi$.
For a small one, the frozen Jacobian adds to the error of the linearisation by $(\nabla \phi - \nabla \phi^\star) \Delta \xi$, which is proportional to the step.

The integrator evaluates the residual and its Jacobian at the $N_q$ quadrature nodes of \eqref{eq:irm}, whereas an IRK scheme on the same trial space uses the $N_s$ collocation points of \eqref{eq:coll}.
The quadrature nodes buy a more accurate $s^\star$ on the same mesh, because the residual is suppressed over the entire shooting interval and across the equations.
The gain over an IRK scheme therefore sits mainly in $s^\star$ rather than $\nabla \phi^\star$.

The sensitivity is thus where the frozen Jacobian of Section~\ref{sec:design} reduces the computational cost.
Compared with the exact $\mathrm{d}s^\star/\mathrm{d}\xi$, the frozen Jacobian tolerates the first-order error that Theorem~\ref{thm:gap} bounds at $s^\star$, while needing neither the second derivative of $F$ for the sensitivity nor the third for the Lagrangian Hessian contribution of $\phi$.
At convergence of the SQP, the QP steps $\Delta \tilde x_1$ and $\Delta \xi$ are zero, so \eqref{eq:lin} reduces to $\tilde x_1 = \phi(\xi)$: the solution satisfies \eqref{eq:nlp-f} independently of $\nabla \phi^\star$, which enters only the stationarity condition of \eqref{eq:nlp}.

\section{Numerical Experiments}
\label{sec:exp}

\subsection{Computational Efficiency}
\label{sec:eff}

\begin{figure}
    \centering
    \includegraphics[width=\columnwidth]{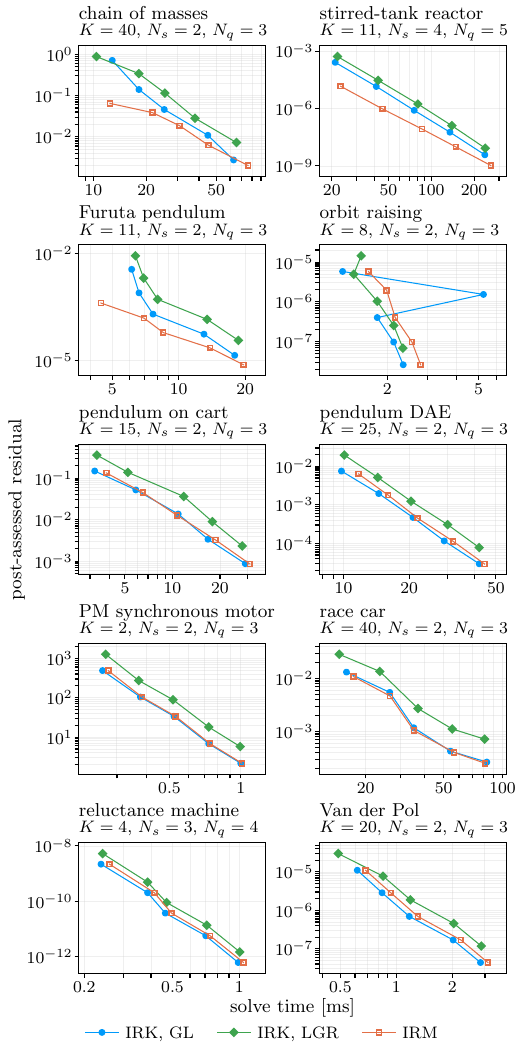}
    \vspace{-5ex}
    \caption{Post-assessed residual against solve time for IRK and IRM. The first point of each line corresponds to the $K$ shown above the panel; from each point to the next, the number of intervals is multiplied by $\sqrt2$ and rounded to a nearby integer.}
    \label{fig:wp}
    \vspace{-4ex}
\end{figure}

The IRM integrator is benchmarked against the IRK integrator of \texttt{acados} with Gauss--Legendre (GL) and Legendre--Gauss--Radau (LGR) collocation points on the ten problems of Fig.~\ref{fig:wp}.
Here LGR is the Radau IIA variant, as implemented in \texttt{acados}~\cite{Frey2023}.
The NLP is solved by SQP with \texttt{HPIPM}~\cite{Frison2020} as the QP solver, to the \texttt{acados} default tolerance of $10^{-6}$ and from a cold start.
The time reported is the total solve time measured by \texttt{acados} compiled with \texttt{OpenMP} off, the minimum over $10$~repeated solves, on an Intel Core i9-14900K under \texttt{Windows Subsystem for Linux~2}.

Each problem is run at the $N_s$ and $N_q$ given in its panel of Fig.~\ref{fig:wp}, with one step per shooting interval and a piecewise-constant control, at five numbers of intervals starting from the $K$ given and increasing by a factor of roughly $\sqrt2$.

The residual is assessed from the converged solution.
The stage values each integrator returns are exported, and from them the state polynomial \eqref{eq:poly} of every interval is reconstructed, for IRK by integrating the interpolant of its stage derivatives.
The post-assessed residual is the integrated residual \eqref{eq:local} summed over the $K$ intervals, evaluated as in \eqref{eq:irm}, whose quadrature error is kept small by using $10$~Gauss--Legendre nodes per interval.
The points of each integrator at each $K$ value, joined in order of $K$, show the post-assessed residual against the time spent on the overall solve.

Points towards the bottom left of a panel are more efficient, reaching a smaller residual in less time.
The solve time of IRM is typically slightly longer than that of IRK, as the extra quadrature nodes and the formation of the Gauss--Newton matrix increase the integration time (by a median of $23\%$ per integrator call against GL in the benchmark).
With \texttt{OpenMP} on, the median ratio of the IRM to the GL solve time falls from $1.09$ to $1.02$ ($16$~threads), as the integration runs in parallel over the shooting intervals and so contributes less to the overall solve.
LGR is less accurate than GL on almost all problems, by a nearly constant factor.
IRM is much more accurate than GL on three of the ten problems and not worse on the others, because the residual is suppressed over the entire trajectory and across the equations.
IRM is therefore a solid alternative to IRK in terms of efficiency.
On these three problems the gap between the IRK and IRM residuals is widest on the coarsest meshes, suggesting a larger benefit on coarse meshes.
These conclusions come from converged SQP solves and are yet to be tested in the real-time iteration, which mainly differs in how many QPs are solved before the control is updated~\cite{Verschueren2022}.

\subsection{Stiff Problems}
\label{sec:stiff}

Although LGR is not as accurate as GL on the problems of Fig.~\ref{fig:wp}, its Radau IIA variant used here is L-stable whereas GL is only A-stable~\cite{Hairer1996}.
To demonstrate their properties in solving stiff problems, consider a system with dynamics $\dot x = \lambda x$.
On intervals of equal length $h$, each integrator then gives $\tilde x_k = \rho(h\lambda)\, \tilde x_{k-1}$, where $\rho$ is its stability function.
A-stability requires $|\rho(h\lambda)| \le 1$ for every $\lambda$ with non-positive real part.
L-stability also requires $\rho(-\infty) := \lim_{h\lambda \to -\infty} \rho(h\lambda) = 0$ for the numerical solution of a stiff problem to decay like the exact one.
With $\rho(-\infty) = (-1)^{N_s}$, the numerical solution of GL does not decrease~\cite{Hairer1996}, whereas that of IRM decreases by a factor of $N_s + 1$ per interval with ${\rho(-\infty) = (-1)^{N_s}/(N_s+1)}$, proved in Appendix~\ref{app:stiff}.
Only IRK schemes of lower order than GL at the same $N_s$, such as the Radau IIA variant of LGR, have a smaller $|\rho(-\infty)|$ than IRM~\cite{Hairer1996}.

The three integrators are run on the stiff test problem~\cite{Prothero1974},
\begin{equation}
    \label{eq:pr}
    \dot x = \lambda \big( x - \sin t \big) + \cos t , \qquad x(0) = 1 .
\end{equation}
Problem~\eqref{eq:pr} with $\lambda = -10^6$ is integrated over $[0, 10]$ on $20$~intervals with one step per interval, $N_s = 4$ and $N_q = 5$.

\begin{figure}
    \centering
    \includegraphics[width=\columnwidth]{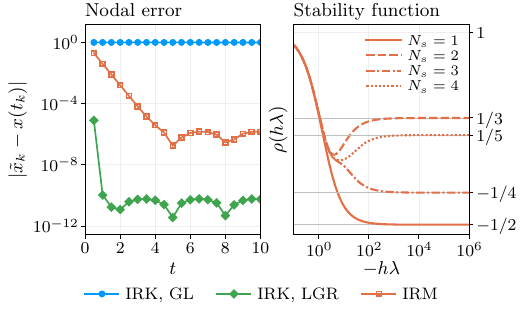}
    \caption{Nodal error against $t$ for IRK and IRM, and $\rho(h\lambda)$ of IRM.}
    \label{fig:stiff}
\end{figure}

The left panel of Fig.~\ref{fig:stiff} plots the nodal error $|\tilde x_k - x(t_k)|$ at each $t_k$.
The nodal error of GL stays at about $1$ over the whole horizon while that of LGR drops to $8 \times 10^{-6}$ after the first interval and to about $10^{-10}$ after the second.
For IRM, the error falls by a factor of $5$ per interval, as $\rho(-\infty) = 1/5$ predicts for $N_s = 4$, and then settles at about $10^{-6}$.
The right panel shows $\rho(h\lambda)$ of IRM for $N_s = 1, \ldots, 4$, which tends to $(-1)^{N_s}/(N_s+1)$ as $-h\lambda$ grows.

Overall, IRM is at least comparable to GL and better than LGR in terms of efficiency, while only the Radau IIA variant of LGR is better in terms of $\rho(-\infty)$.
The benchmark is available at \url{https://github.com/Kailai-Shi/acados/tree/13eb00d}.

\section{Conclusions}
\label{sec:end}

This paper made integrated residual methods applicable to NMPC by building the residual minimisation into the integrator of direct multiple shooting.
The NLP therefore stays the standard multiple shooting NLP solved by SQP, whereas the existing IRMs are all collocation-type and developed for accuracy rather than for efficient NMPC.

The exact sensitivity of an IRM integrator needs derivatives one order higher than IRK, as the Jacobian of the residual depends on the state parameters.
Freezing the Jacobian at the stage solution removed this dependence and hence the extra order.
The analysis bounded the resulting first-order error of the sensitivity, and one factor of the bound is the square root of the minimised residual.
At convergence of the SQP this error perturbs only the stationarity condition of the NLP without entering the stage solve of the integrator, so every interval keeps the accuracy of IRM.

The benchmarks showed that IRM is much more accurate than GL and LGR on three of the ten problems and not worse on the others, at a slightly longer solve time, while LGR is less accurate than GL.
In terms of $\rho(-\infty)$, IRM is better than GL and only worse than some IRK schemes of lower order than GL, such as the Radau IIA variant of LGR.

Admittedly, these results come from open-loop solves from a cold start, and continued research in closed loop is required to establish whether the gain over IRK holds in NMPC.

\appendices

\section{Proof of Proposition~\ref{prop:gn}}
\label{app:gn}

Expanding the objective of \eqref{eq:gnstep} and collecting the sums as~\eqref{eq:irm}, \eqref{eq:grad} and the $H$ of Algorithm~\ref{alg:gn} gives
\begin{equation*}
    \mathcal{R} + \big(\nabla_{\!s}\mathcal{R}\big)^\top \Delta s + \tfrac12 \Delta s^\top H \Delta s .
\end{equation*}
Here $\Delta s^\top H \Delta s = \sum_q w_q \lVert J_q \Delta s \rVert_2^2 > 0$ for $\Delta s \neq 0$, because ${w_q > 0}$ and the stacked $J_q$ has full column rank, so ${H \succ 0}$.
The objective is therefore strictly convex, and its unique minimiser solves $H\Delta s = -\nabla_{\!s}\mathcal{R}$, the step of Algorithm~\ref{alg:gn}.

\section{Proof of Theorem~\ref{thm:gap}}
\label{app:gap}

With $F$ twice continuously differentiable and $\partial g/\partial s = H^\star + E$ from~\eqref{eq:hess} nonsingular at $s^\star$, the implicit function theorem gives a locally unique continuously differentiable branch $\xi \mapsto s^\star(\xi)$ of solutions of~\eqref{eq:stat} through $s^\star$.
Its derivative solves~\eqref{eq:ift} with ${\partial g/\partial \xi = G_\xi^\star + E_\xi}$ from~\eqref{eq:grad}, and subtracting $S^\star$ gives
\begin{equation*}
    \frac{\mathrm{d}s^\star}{\mathrm{d}\xi} - S^\star
    = -(H^\star+E)^{-1}\big[\, G_\xi^\star + E_\xi + (H^\star+E)\, S^\star \big] ,
\end{equation*}
which is \eqref{eq:gap} by ${H^\star S^\star = -G_\xi^\star}$ from~\eqref{eq:sens}.
By \eqref{eq:EEx} the bracket is the sum over $q$ and $i$ of the matrices bounded by $M$, weighted by $w_q \epsilon_{q,i}$.
The triangle inequality with ${w_q > 0}$, the bound ${\lVert \epsilon_q \rVert_1 \le \sqrt{n_F}\, \lVert \epsilon_q \rVert_2}$ and Cauchy--Schwarz over $q$ with ${\sum_q w_q = h}$ give in turn
\begin{equation*}
    \begin{aligned}
    &\big\lVert E\, S^\star + E_\xi \big\rVert_2
    \le M \sum_q w_q \lVert \epsilon_q \rVert_1
    \le M \sqrt{n_F} \sum_q w_q \lVert \epsilon_q \rVert_2 \\
    &\quad \le M \sqrt{n_F h} \, \Big( \sum_q w_q \lVert \epsilon_q \rVert_2^2 \Big)^{1/2}
    = M \sqrt{2 n_F h \, \mathcal{R}} ,
    \end{aligned}
\end{equation*}
where the last step is~\eqref{eq:irm}.
Taking norms in~\eqref{eq:gap} then gives~\eqref{eq:gapbound}.

\section{The Stiff Limit of IRM}
\label{app:stiff}

For $\dot x = \lambda x$ with $\lambda < 0$, write $\theta := (t - t_{k-1})/h$ and let $p(\theta) := \tilde x^{(k)}(t)$, by~\eqref{eq:poly} a polynomial of degree at most $N_s$ with ${p(0) = s_0^{(k)} = \tilde x_{k-1}}$.
Then~\eqref{eq:res} gives $\epsilon^{(k)} = (p' - h\lambda\, p)/h$, so the objective of~\eqref{eq:irm} divided by $\lambda^2/2$ satisfies
\begin{equation*}
    \sum_q w_q \Big( \frac{p'(\theta_q)}{h\lambda} - p(\theta_q) \Big)^2
    \xrightarrow{\;h\lambda \to -\infty\;}
    h \int_0^1 p^2 \, \mathrm{d}\theta ,
\end{equation*}
where Gauss--Legendre quadrature is exact since $p^2$ has degree at most ${2N_s \le 2N_q - 1}$, as $N_q > N_s$ in~\eqref{eq:irm}.
The left side is a quadratic in $s^{(k)}$ with coefficients polynomial in $1/(h\lambda)$, and the right side is strictly convex in $s^{(k)}$.
The minimising $p$ therefore tends to the minimiser of $\int_0^1 p^2 \, \mathrm{d}\theta$ subject to ${p(0) = \tilde x_{k-1}}$.

In the shifted Legendre polynomials $\psi_j$ on $[0,1]$, with $\psi_j(0) = (-1)^j$, $\psi_j(1) = 1$ and $\int_0^1 \psi_j \psi_l \, \mathrm{d}\theta = \delta_{jl}/(2j+1)$, write this limit as $p = \sum_j a_j \psi_j$.
Minimising $\sum_j a_j^2/(2j+1)$ subject to $\sum_j (-1)^j a_j = \tilde x_{k-1}$ gives ${a_j \propto (-1)^j (2j+1)}$, so
\begin{equation*}
    \rho(-\infty) = \frac{p(1)}{p(0)}
    = \frac{\sum_j (-1)^j (2j+1)}{\sum_j (2j+1)}
    = \frac{(-1)^{N_s}}{N_s+1} .
\end{equation*}

\bibliographystyle{IEEEtran}
\bibliography{reference}

\end{document}